\documentclass[12pt]{amsart}
\usepackage{amsmath}

\usepackage{amsmath,amssymb,amsthm,enumerate,color,graphicx}
\usepackage{tikz-cd}
\usepackage[colorlinks=true,citecolor=magenta,urlcolor=blue]{hyperref}

\usepackage[capitalise]{cleveref}
\crefname{theorem}{Theorem}{Theorems}
\crefname{lemma}{Lemma}{Lemmas}
\crefname{corollary}{Corollary}{Corollaries}
\crefname{proposition}{Proposition}{Propositions}
\crefname{conjecture}{Conjecture}{Conjectures}
\crefname{question}{Question}{Questions}
\crefname{definition}{Definition}{Definitions}
\crefname{example}{Example}{Examples}
\crefname{remark}{Remark}{Remarks}
\crefname{question}{Question}{Questions}
\crefname{enumi}{}{}
\crefname{equation}{}{}

\newtheorem{theorem}{Theorem}[section]
\newtheorem{corollary}[theorem]{Corollary}
\newtheorem{lemma}[theorem]{Lemma}
\newtheorem{proposition}[theorem]{Proposition}

\theoremstyle{definition}

\theoremstyle{remark}

\newcommand{\vol}{{\rm Vol}}

\newcommand{\C}{\mathbb C}

\newcommand{\PP}{\mathbb P}

\newcommand{\beq}{\begin{equation}}
\newcommand{\eeq}{\end{equation}}

\makeatletter
\newsavebox\myboxA
\newsavebox\myboxB
\newlength\mylenA

\newcommand*\xoverline[2][0.9]{%
    \sbox{\myboxA}{$\m@th#2$}%
    \setbox\myboxB\null
    \ht\myboxB=\ht\myboxA%
    \dp\myboxB=\dp\myboxA%
    \wd\myboxB=#1\wd\myboxA
    \sbox\myboxB{$\m@th\overline{\copy\myboxB}$}
    \setlength\mylenA{\the\wd\myboxA}
    \addtolength\mylenA{-\the\wd\myboxB}%
    \ifdim\wd\myboxB<\wd\myboxA%
       \rlap{\hskip 0.5\mylenA\usebox\myboxB}{\usebox\myboxA}%
    \else
        \hskip -0.5\mylenA\rlap{\usebox\myboxA}{\hskip 0.5\mylenA\usebox\myboxB}%
    \fi}
		
\makeatother

\def\sideremark#1{\ifvmode\leavevmode\fi\vadjust{\vbox to0pt{\vss
 \hbox to 0pt{\hskip\hsize\hskip1em
 \vbox{\hsize2.7cm\tiny\raggedright\pretolerance10000
  \noindent #1\hfill}\hss}\vbox to8pt{\vfil}\vss}}}

\begin{document}
\title[]{Dimensions of $p$-Bergman spaces of pseudoconvex balanced domains}
\author{Shreedhar Bhat}
\address{Manipal Institute of Technology Bengaluru, Manipal Academy of Higher Education, Manipal, Karnataka, India}
\email{shreedhar.bhat@manipal.edu} 
\author{Achinta Kumar Nandi}
\address{Department of Mathematics, University of California San Diego, La Jolla, CA}
\email{anandi@ucsd.edu} 

\date{\today}

\begin{abstract}
We study the dimensions of $p$-Bergman spaces of pseudoconvex balanced domains for $1\leq p<\infty$. We prove that the $p$-Bergman space of every pseudoconvex
balanced domain in $\mathbb C^2$ is either trivial or infinite-dimensional when $1\leq p<4$. In contrast, for every $p>4$ and $n\geq2$, we construct pseudoconvex balanced domains in $\mathbb C^n$ whose $p$-Bergman spaces have finite positive dimension. Moreover, for every $p\geq8$ and $n\geq2$, we show that every positive integer can be realized as the dimension of the $p$-Bergman space of a pseudoconvex balanced domain in $\mathbb C^n$.
\end{abstract}


\maketitle

\section{Introduction and Main Results}
For a domain $\Omega \subset \mathbb{C}^n$ and for $1 \leq p < \infty$, the $p$-Bergman space of $\Omega$, denoted by $A^p(\Omega)$, is the space of all $L^p$-integrable holomorphic functions,
$$
A^p(\Omega) := \{f \in \mathcal{O}(\Omega): \int_\Omega |f|^p \,dV < \infty\},
$$
where $\mathcal{O}(\Omega)$ denotes the space of holomorphic functions of $\Omega$. 
One of the fundamental questions in the study of $p$-Bergman space is how the geometry of the domain $\Omega$ and the exponent $p$ determine the dimension of the Bergman space. On a bounded domain, since polynomials are all integrable, the dimension of the Bergman space is infinite of all exponents $p\in [1,\infty)$.  On an unbounded domain, integrability at infinity makes triviality and finite dimensionality possible.

The classical dimensional question goes back to Wiegerinck, who proved that the Bergman space of a planar domain is either trivial or infinite-dimensional and constructed domains in $\mathbb C^2$ with positive finite-dimensional Bergman spaces \cite{wiegerinck1984domains}. Carleson's potential-theoretic work characterized nontriviality in the planar case \cite{Carleson1998SelectedPO}. Wiegerinck asked whether the zero-or-infinity dichotomy holds for pseudoconvex domains. The question stimulated results for several classes of unbounded domains, including Jucha's work on Hartogs domains \cite{jucha2012remark}. Pflug and Zwonek proved the dichotomy for classical Bergman spaces on pseudoconvex balanced domains in $\mathbb C^2$ and characterized the domains in that class whose Bergman spaces are trivial \cite{PZ}. Recently, Yuan constructed pseudoconvex domains with one-dimensional classical Bergman spaces in every dimension $n \geq 2$, disproving the conjectured dichotomy in full generality \cite{yuan2026pseudoconvex}.

The dependence on $p$ brings a different aspect of the question into view. Works such as \cite{Ning2016OnCn, Chen2021OnTheory, Li2023OnTheory, Chen2022SomeMetric}  have developed the theory of $p$-Bergman kernels and metrics beyond the Hilbert-space setting. Chakrabarti, Edholm, and McNeal
demonstrated that familiar duality and approximation properties of Bergman spaces can fail in $L^p$ settings
\cite{chakrabarti2019duality}. Concerning dimension specifically, Bhat and Nandi obtained criteria for infinite dimensionality on pseudoconvex domains, including balanced domains \cite{bhat2026dimension}. The authors along with Ganguly subsequently constructed, for every $n\geq2$, $p>2$, and
$m\in\mathbb N$, domains with real-analytic strongly pseudoconvex boundary whose $p$-Bergman spaces have dimension $m$ \cite{bhat2026strongly}. These developments motivate a closer examination of what the additional symmetry of a balanced domain permits.

A balanced domain can be written as
$$
D_h=\{z\in\mathbb C^n:h(z)<1\},
$$
where $h:\mathbb C^n\to[0,\infty)$ is upper semicontinuous and
homogeneous:
$$
h(\lambda z)=|\lambda|h(z) \qquad(\lambda\in\mathbb C,\ z\in\mathbb C^n).
$$
Pseudoconvexity of $D_h$ is equivalent to plurisubharmonicity of $\log h$, with the convention $\log 0=-\infty$ \cite{PZ}. The circle action on $D_h$ decomposes a holomorphic function into homogeneous components.
For $1\leq p<\infty$, averaging over this action preserves $A^p(D_h)$. Consequently, the dimension problem can be studied through the integrability of homogeneous polynomials, whose behavior reflects the geometry of $h$ along complex directions.

Our first result extends the classical balanced-domain dichotomy throughout the range $1\leq p<4$. It also shows that below $p=2$, changing the exponent does not change the dimension.
\begin{theorem}\label{th:[1,4)}
Let $D_h \subset \mathbb{C}^2$ be a balanced pseudoconvex domain. Then $A^p(D_h)$ is either trivial or infinite dimensional, for $1 \leq p < 4$.
\end{theorem}

The dichotomy established in the preceding theorem breaks down when $p > 4$. In fact, in every complex dimension $n \geq 2$, there exist balanced pseudoconvex domains whose $p$-Bergman spaces are nontrivial and finite-dimensional.

\begin{theorem}\label{th:p>4}
Let $p > 4$. Then for each $n \geq 2$ there exists a balanced pseudoconvex domain $D_h \subset \mathbb{C}^n$ with $0 < \dim A^p(D_h) < \infty$.
\end{theorem}

For $p \geq 8$, a stronger conclusion holds. Not only can the  $p$-Bergman space be nontrivial and finite-dimensional, but its  dimension can be prescribed arbitrarily. 

\begin{theorem}\label{th:p greater than 8}
Let $p \geq 8$ and $n \geq 2$. Then for each $m \in \mathbb{N}$ there exists balanced pseudoconvex domains $D_{h,p,m} \subset \mathbb{C}^n$ such that $\dim A^p(D_{h,p,m}) = m.$
\end{theorem}

The idea behind the proof of Theorem~\ref{th:[1,4)} is to translate the integrability of homogeneous polynomials into conditions on their zero multiplicities in terms of the Lelong numbers of $\log h$ in local projective charts. In dimension two, this gives an exact formula for the dimension of each homogeneous component of $A^p(D_h)$. If $R_{d,p}$ denotes the sum of the required zero multiplicities of a homogeneous polynomial of degree $d$, it suffices to show that $R_{d,p}\leq d$ for arbitrarily large $d$, provided $A^p(D_h)$ is nontrivial. See proposition \ref{prop:C2}. 

The proofs of Theorems~\ref{th:p>4} and \ref{th:p greater than 8} rely on constructing $\log h$ so that we can control $R_{d,p}$. To this end, we consider
a countable family of hyperplanes in general position and define
\[
 \log h(z)=\sum_{j\geq0}\alpha_j\log|L_j(z)|,
 \qquad \alpha_j>0,\quad \sum_{j\geq0}\alpha_j=1,
\]
where the $L_j$ are suitably chosen linear forms defining these hyperplanes. The advantage of this construction is that the integrability of a homogeneous polynomial is determined entirely by its vanishing orders along the hyperplanes. By choosing the coefficients $\alpha_j$ appropriately, we can arrange that $R_{d,p}\leq d$ for some $d$, but $R_{d,p}>d$ for all sufficiently large $d$.
For $p\geq8$, we obtain finer control over $R_{d,p}$, which allows us to prescribe both the degrees and the number of nonzero homogeneous components, each of which is one-dimensional.

\subsection{Acknowledgement} The first author would like to thank Harold Boas for introducing him to the subject. The second author would like to thank Ji{\v r}{\' i} Lebl and Sean Curry for their inspiration and encouragement.

\subsection{AI Statement} ChatGPT $6$ (OpenAI) was used to improve the exposition of the manuscript and to assist in the development of some
of the mathematical arguments. The authors take full responsibility for the mathematical content of the paper.

\section{Preliminary observations}
By $H^{(n)}_d$ we denote the degree $d$ homogeneous polynomials on $n$ variables.
\begin{lemma}\label{lem:homog}
Let $D_h \subset \mathbb{C}^n$ be a balanced domain and $1 \leq p < \infty$. For $ m \geq 0$,
$$
f_m (z) = \frac{1}{2\pi} \int_0^{2 \pi} f(e^{i\theta} z) e^{-i m \theta} \,d \theta 
$$
is the homogeneous term of degree $m$ of $f \in A^p(D_h)$ with $\|f_m \|_p \leq \|f\|_p$, and consequently $f_m \in A^p(D_h)$. 
\end{lemma}

\begin{proof}
Pick $f \in A^p(D_h)$ and write $f = \sum_{r \ge 0} f_r(z)$, where $f_r \in H^{(n)}_r$ for each $r \ge 0$. For any $m \ge 0$, it follows that
$$
f_m(z) = \frac{1}{2\pi} \int_0^{2\pi} f(e^{i \theta} z) e^{-im\theta} \,d\theta.
$$
Using Jensen's inequality and Fubini's theorem, it also follows that
\begin{align*}
    \|f_m\|^p_p &= \int_{D_h} \left| \frac{1}{2 \pi} \int_0^{2\pi} f(e^{i\theta} z) e^{-im\theta} \,d\theta \right|^p \,dV \le \frac{1}{2\pi} \int_{D_h} \int_0^{2 \pi} |f(e^{i\theta} z)|^p \,d\theta \,dV \\
    &\leq \frac{1}{2\pi} \int_0^{2\pi} \|f\|^p_p \,d\theta = \|f\|^p_p.
\end{align*}
Therefore $f_m \in A^p(D_h)$ for all $m \in \mathbb{N} \cup \{0\}$.
\end{proof}

\begin{lemma}\label{lem:radial}
Let $D_h$ be a balanced domain, $Q\in H_d^{(n)}$, and $p>0$. Then
\begin{equation}\label{eq:radial}
\int_{D_h}|Q|^p\,dV = \frac{2\pi}{pd+2n} \int_{\C^{n-1}}|Q(\zeta,1)|^p h(\zeta,1)^{-pd-2n}\,dV(\zeta),
\end{equation}
with both integrals may be infinite. In particular, $Q\in A^p(D)$ if and only if the corresponding weighted integrand is locally integrable in every affine chart
of $\mathbb P^{n-1}$.
\end{lemma}

\begin{proof}
Consider the change of coordinates $\Phi: \mathbb{C}^{n-1} \times \mathbb{C}^* \to \mathbb{C}^n \setminus \{z_n =0\}$ defined as $(\zeta, w) \mapsto (w\zeta, w)$. Writing $z = (w\zeta, w)$ it follows that $dV(z) = |w|^{2n-2} dV(\zeta) dV(w)$, and  
$$
\Phi^{-1}(D_h \setminus \{z_n =0\}) = \{(\zeta, w) \in \mathbb{C}^{n-1} \times \mathbb{C}^*: |w| h(\zeta, 1) < 1\}.
$$
Using the homogeneity of $Q$ and the above change of coordinates the following integral can be written as
$$
\int_{D_h \setminus \{z_n = 0\}} |Q|^p \,dV(z) = \int_{\mathbb{C}^{n-1}} |Q(\zeta,1)|^p \left( \int_{|w|h(\zeta,1)< 1} |w|^{2n+ pd-2} \,dV(w) \right) \,dV(\zeta),
$$
where for fixed $\zeta$ we have
$$
\int_{|w|h(\zeta,1)< 1} |w|^{2n+pd -2} \,dV(w) = \frac{2\pi}{2n + pd} h(\zeta, 1)^{-2n-pd}.
$$
\end{proof}

\section{Two dimensional balanced domains}
We shall consider two dimensional balanced domains. Throughout this section, let $D_h\subset\mathbb C^2$ be a pseudoconvex balanced domain. If $h\equiv0$, then $D_h=\mathbb C^2$ and $A^p(D_h)=\{0\}$ for every
$1\leq p<\infty$. Henceforth, assume that $h\not\equiv0$. First, we shall use the normalization $dd^c = \frac{i}{\pi} \partial \bar{\partial}$ so that $dd^c \log |z| = \delta_0$ on $\mathbb{C}$. The local representatives of $\log h$ are subharmonic, and $dd^c \log h$ define a positive measure $\mu$ on $\mathbb{CP}^1$ of total mass one. For each $v \in \mathbb{P}^1$, define $\alpha_v := \mu(\{v\})$. A point $v \in \mathbb{P}^1$ is called an atom if $\alpha_v > 0$. Since the total mass of $\mu$ is one, it follows that $\sum_{v \in \mathbb{P}^1} \alpha_v \leq 1$, cf. \cite[\S~3.2]{PZ}. 

Note that any $Q \in H^{(2)}_d$ can be thought of as a global holomorphic section of $\mathcal{O}_{\mathbb{P}^1}(d)$. If $Q$ is non-zero, by $m_v(Q)$ we denote the order of vanishing of $Q$ at $v$.

Identifying $\mathbb{C}$ with the affine chart $\{[z_1:z_2]: z_2 \neq 0\}$ by $\zeta \mapsto [\zeta: 1]$, note that the weighted integrand in lemma \ref{lem:radial} together with the area element defines a measure on $\mathbb{P}^1$. Thus $Q \in A^p(D_h)$ iff this measure is locally integrable near every point in $\mathbb{P}^1$. We now deduce the criterion for a degree $d$ homogeneous polynomial to be in the $p$-Bergman space of $D_h$.

\begin{proposition}\label{prop:C2}
Let $p > 0$ and $0 \ne Q \in H_d^{(2)}$. Then
\begin{equation}\label{eq:C2criterion}
 Q\in A^p(D_h) \quad \iff \quad m_v(Q) > \alpha_v \left(d+\frac{4}{p}\right)-\frac{2}{p},
\end{equation}
for all $v \in \PP^1$. Set
\begin{equation}\label{eq:required}
 R_{d,p}=\sum_{v\in\PP^1}
 \max\left\{0,
  \left\lfloor\alpha_v\left(d+\frac4p\right)-\frac2p\right\rfloor+1
 \right\}.
\end{equation}
The sum has only finitely many nonzero terms, and
$$
\dim\bigl(A^p(D)\cap H_d^{(2)}\bigr) =\max\{0,d-R_{d,p}+1\}.
$$
\end{proposition}

\begin{proof}
To prove this, we first determine the conditions for local $L^p$-integrability of homogeneous polynomials in $\mathbb{P}^1$ and use it to count the homogeneous polynomials in $A^p(D_h)$.

Pick $v \in \mathbb{P}^1$, and choose an affine chart $z$ centered at $v$. Suppose $q(z)$ and $u(z)$ are the local representatives of $Q$ and $\log h$ respectively. By lemma \ref{lem:radial}, $|q(z)|^p e^{-(pd + 4) u(z)}$ must be locally integrable near every point in order to have $Q \in A^p(D_h)$. Suppose $q(z) = z^{m_v(Q)} g(z)$ near $0$, for some holomorphic $g$ with $g(0) \neq 0$. Also, as $\alpha_v = (dd^c u)(\{0\})$, the Lelong number of $u(z)$ at $0$ is $\alpha_v$. By Riesz decomposition it follows that $u(z) = \alpha_v \log |z| + w(z)$, where $w(z)$ is a subharmonic function with zero Lelong number at the origin. Therefore near the origin the integrand can be written as
$$
|q(z)|^p e^{-(pd+4)u(z)} = |z|^{p m_v(Q) -(pd + 4)\alpha_v} |g(z)|^p e^{-(pd+4)w(z)}.
$$
The right hand side is integrable near the origin if and only if $p m_v(Q) - (pd + 4)\alpha_v > -2$. Thus $Q \in A^p(D_h)$ if and only if $m_v(Q) > \alpha_v \left(d + \frac{4}{p}\right) - \frac{2}{p}$, for all $v \in \mathbb{P}^1$.

To compute the dimension of $A^p(D_h) \cap H^{(2)}_d$, we need to count the number of degree $d$ homogeneous polynomials that satisfy the above inequality. By the above inequality, the order of vanishing $m_v(Q)$ of $Q$ at any $v \in \mathbb{P}^1$ is non-negative and at least 
$$
r_v = \max \left\{0, \left\lfloor \alpha_v \left(d + \frac{4}{p}\right) - \frac{2}{p} \right\rfloor +1 \right\}.
$$ Note that $r_v$ is positive only when $\alpha_v \geq 2(pd + 4)^{-1}$. Since $\sum_{v \in \mathbb{P}^1} \alpha_v \leq 1$ there are only finitely many $v$ with $\alpha_v \geq 2(pd + 4)^{-1}$. 

Let $L_v$ be the linear form that vanishes at $v \in \mathbb{P}^1$. Since $m_v(Q) \geq r_v$, the homogeneous $Q \in A^p(D_h) \cap H^{(2)}_d$ can be expressed as
$$
Q = \left( \prod_{v \in \mathbb{P}^1} L^{r_v}_v \right) P,
$$
for some homogeneous $P$. Clearly, we must have $\sum_{v \in \mathbb{P}^1} r_v = R_{d,p} \leq d$, and hence $P$ is homogeneous in two variables of degree $d - R_{d,p}$. Since the dimension of degree $d$ homogeneous polynomials in two variables in $d+1$, the dimension of $ A^p(D_h) \cap H^{(2)}_d$ is $d - R_{d,p} + 1$ whenever it is non-trivial. This completes the proof.
\end{proof}

The case $p=2$ recovers the criterion of Pflug-Zwonek \cite[Theorem 11]{PZ}.

\begin{lemma}\label{lem:mass-support}
Let $1\le p<\infty$, and $S = \sum_{v\in\PP^1} \alpha_v$.
\begin{itemize}
\item[(i)] If $S<1$, then $\dim(A^p(D)\cap H_d^{(2)}) =(1-S)d+o(d)$ as $d \to \infty$.
\item[(ii)] If $S=1$ and $\alpha_v>0$ for only finitely many $v \in \PP^1$, then $A^p(D_h)$ is either trivial or infinite-dimensional. In particular, if $A^p(D_h) \cap H^{(2)}_{d_0} \neq \{0\}$ for some $d_0 \geq 0$ then $A^p(D_h) \cap H^{(2)}_{d} \neq \{0\}$ for infinitely many $d \geq 0$.
\end{itemize}
\end{lemma}

\begin{proof}
Write $r_v(d) = \max \left\{ 0, \left \lfloor \alpha_v \left( d + \frac{4}{p} \right) - \frac{2}{p} \right \rfloor + 1 \right \}$. To prove part (i), first note that $\frac{r_v(d)}{d} \to \alpha_v$ as $d \to \infty$. Indeed, if $\alpha_v > 0$, as $d \to \infty$ the term $r_v(d) \to \infty$ and $\frac{r_v(d)}{d} \to \alpha_v$. In case $\alpha_v = 0$ it is immediate that $r_v(d) =0$. Since it follows that
$$
0 \leq \frac{r_v(d)}{d} \leq \left( 1+ \frac{p}{2} \right) \left(1 + \frac{4}{pd} \right) \alpha_v,
$$
using dominated convergence theorem we obtain $\lim_{d \to \infty} \frac{R_{d,p}}{d} = \sum \alpha_v = S$. Therefore, $R_{d,p} = Sd + o(d)$ and using \ref{prop:C2} $\dim A^p(D_h) \cap H^{(2)}_d = \max \{ 0, (1-S) d + o(d)\}$ for sufficiently large $d$. This proves part (i).

To prove part (ii), first suppose $v_1, \dots, v_N$ are the atoms of positive mass, and write $\alpha_j = \alpha_{v_j}$ for all $1 \leq j \leq N$. So $\sum_1^N \alpha_j = 1$. Suppose $A^p(D_h)$ is non-trivial. By lemma \ref{lem:homog} there is some non-zero $Q \in A^p(D_h) \cap H^{(2)}_d$ for some $d \geq 0$. Using $Q$ we shall construct homogeneous polynomials of arbitrarily large degree that belong to $A^p(D_h)$.

For each $j$, let $L_j$ be the linear form with $v_j \in \mathbb{P}^1$ as its zero. Consider the homogeneous polynomial
$$
\tilde{Q} = Q \prod_{j=1}^N L^{a_j}_j,
$$
where $a_1, \dots, a_N$ are non-negative integers. Say, $\sum_1^N a_j = q$. Then $\tilde{Q}$ is a homogeneous polynomial of degree $d + q$ and $m_{v_j}(\tilde{Q}) = m_{v_j}(Q) + a_j$. By proposition \ref{prop:C2} it follows that $\tilde{Q} \in A^p(D_h)$ if and only if
$$
m_{v_j}(Q) + a_j > \alpha_j \left( d + q + \frac{4}{p} \right) - \frac{2}{p},
$$
for all $1 \leq j \leq N$. The integrability condition at other points is immediate since the atomic mass at these points are zero. Rewriting the above inequality in terms of integrability of $Q$, we obtain
$$
m_{v_j}(Q) - \alpha_j \left( d + \frac{4}{p} \right) + \frac{2}{p} + a_j - q \alpha_j > 0,
$$
where the sum of the first three terms is known to be positive since $Q \in A^p(D_h)$. Thus if we can choose arbitrarily large integers $q$, and non-negative integers $a_1, \dots, a_N$ satisfying $\sum_1^N a_j = q$ and $a_j - q \alpha_j \to 0$ for all $j$ then the required inequalities remain valid for all $j$ and for all sufficiently large $q$. By proposition \ref{prop:simultaneous-approximation} in the appendix, there exists $(q_k)_{k \in \mathbb{N}}$ and $(a_{j,k})_{k \in \mathbb{N}}$ such that
$$
\sum a_{j,k} = q_k, \qquad \lim_{k \to \infty} a_{j,k} - q_k \alpha_j = 0.
$$
Consider the homogeneous polynomials
$$
Q_k = Q \prod_{j=1}^N L_j^{a_{j,k}}, 
$$
and note that $\deg Q_k = d + q_k$, $m_{v_j}(Q_k) = m_{v_j}(Q) + a_{j,k}$. It follows that, for each $j$ and sufficiently large $k$, the following integrability condition holds
$$
m_{v_j}(Q_k) > \alpha_j \left( d + q_k + \frac{4}{p} \right) - \frac{2}{p}.
$$
Thus $Q_k\in A^p(D_h)$ for all sufficiently large $k$. Since $q_k\to\infty$, the degrees of these polynomials tend to infinity, and hence $A^p(D_h)$ is infinite dimensional. 
\end{proof}

We shall prove theorem \ref{th:[1,4)} in two steps. First, we consider the $1 \leq p < 2$ case.
\begin{proposition}\label{prop:subtwo}
Suppose that the total projective atomic mass is $S=1$.
\begin{itemize}
\item[(i)] If $1\leq p<2$ and there are infinitely many atoms, then $A^p(D_h) \cap H_d^{(2)} \neq \{0\}$ for every sufficiently large $d$.
\item[(ii)] If $1\leq p<2$ and there are precisely $N \geq 3$ atoms, then
$A^p(D_h)\cap H_d^{(2)}\neq\{0\}$ for arbitrarily large $d$.
\item[(iii)] If there are precisely one or two atoms, then $A^p(D_h)=\{0\}$ for every $1 \leq p< \infty$.
\end{itemize}
\end{proposition}

\begin{proof}
To prove part (i), we shall show that $A^p(D_h) \cap H^{(2)}_d \neq \{0\}$ for every sufficiently large $d$. By the dimension formula of proposition \ref{prop:C2} it is enough to show that $R_{d,p} \leq d$ for every sufficiently large $d$. By definition it follows that $r_v(d) > 0$ iff $\alpha_v \geq \frac{2}{pd + 4}$. Define
$$
E_d := \{ v \in \mathbb{P}^1: \alpha_v \geq \frac{2}{pd + 4} \}.
$$
As the total atomic mass is $1$, the set $E_d$ is finite and suppose its cardinality is $N_d$. Also since $r_v(d) =0$ whenever $v \notin E_d$, it follows that $R_{d,p} = \sum_{v \in E_d} r_v(d)$. 

To establish $R_{d,p} \leq d$ for large enough $d$, we shall first prove $N_d \to \infty$ as $d \to \infty$. Pick $M \in \mathbb{N}$ and choose $M$ distinct points $v_1, \dots, v_M$ of positive atomic mass, i.e. $\alpha_{v_j} > 0$. There exists $N > 0$ such that for all $d \geq N$ we have
$$
\min_{1 \leq j \leq M} \alpha_{v_j} \geq \frac{2}{pd + 4},
$$
and therefore $v_1, \dots, v_M \in E_d$. Thus, for any $M \in \mathbb{N}$ there exists $N> 0$ such that $N_d \geq M$, i.e. $\lim_{d \to \infty} N_d$ is infinite. For every $v \in E_d$, we have
$$
r_v(d) \leq \alpha_v \left( d + \frac{4}{p} \right) - \left( \frac{2}{p} -1 \right), \quad \text{and} \quad R_{d,p} \leq \left( d + \frac{4}{p} \right) - \left( \frac{2}{p} - 1 \right) N_d.
$$
Since $N_d \to \infty$ as $d \to \infty$, for any fixed $p$ the term $\frac{4}{p} - \left( \frac{2}{p} - 1 \right) N_d$ is negative for large enough $d$. Thus, $R_{d,p} \leq d$ for all sufficiently large $d$, and by the dimension formula in proposition \ref{prop:C2} $\dim A^p(D_h) \cap H^{(2)}_d = d - R_{d,p} +1 > 1$. In fact, using the above estimate for $R_{d,p}$, it follows that $\dim A^p(D_h) \cap H^{(2)}_d \geq \left(\frac{2}{p} - 1 \right) N_d - \frac{4}{p}$. This proves part (i).

To prove part (ii), suppose $v_1, \dots, v_N$ are the distinct points with positive atomic mass. Write $\alpha_{v_j} = \alpha_j$, for all $1 \leq j \leq N$. We shall directly construct homogeneous polynomials in $A^p(D_h)$.

By proposition \ref{prop:simultaneous-approximation} in the appendix, there exists $(q_k)_{k \in \mathbb{N}}, (a_{j,k})_{k \in \mathbb{N}} \subset \mathbb{Z}$ with $q_k \to \infty$ such that
$$
\sum_1^N a_{j,k} = q_k, \qquad a_{j,k} - q_k \alpha_j \to 0,
$$
for every $1 \leq j \leq N$. Since $\alpha_j > 0$ and $q_k \to \infty$ it follows that $a_{j,k} \geq 1$ for all sufficiently large $k$. Let $L_j$ be the linear form with projective zero $v_j$, and consider the polynomial
$$
Q_k = \prod_{j=1}^N L^{a_{j,k}-1}_j.
$$
Then $Q_k$ is homogeneous of degree $d_k:=q_k-N$, with $m_{v_j}(Q_k) = a_{j,k}-1$. To establish $Q_k \in A^p(D_h)$ using proposition \ref{prop:C2}, it is enough to show that
\begin{align*}
m_{v_j}(Q_k) &> \alpha_j \left(d_k + \frac{4}{p} \right) - \frac{2}{p}, \quad \text{or equivalently},\\ 
(a_{j,k} - q_k \alpha_j) &+ \left( \frac{2}{p} -1 \right) + \left( N - \frac{4}{p} \right) \alpha_j > 0.
\end{align*}
Since $a_{j,k} - q_k \alpha_j \to 0$, $1 \leq p < 2$, and $N \geq 3$, it follows that,
$$
m_{v_j}(Q_k) - \alpha_j \left( d_k + \frac{4}{p} \right) + \frac{2}{p} \longrightarrow \left( \frac{2}{p} -1 \right) + \left( N - \frac{4}{p} \right) \alpha_j, 
$$
as $k \to \infty$, and $\left( \frac{2}{p} -1 \right) + \left( N - \frac{4}{p} \right) \alpha_j \geq \left( \frac{2}{p} - 1\right) (1- \alpha_j) + \left(2 - \frac{2}{p} \right) \alpha_j > 0$. Therefore, for $k$ large enough, $m_{v_j}(Q_k) > \alpha_j \left( d_k + \frac{4}{p} \right) - \frac{2}{p}$. At every other $v \in \mathbb{P}^1$, we have $\alpha_v = 0$ and the integrability condition is immediate. Thus $Q_k \in A^p(D_h)$ for sufficiently large $k$, and $A^p(D_h)$ is infinite dimensional. This proves part (ii).

To prove part (iii), first suppose there is $v_1 \in \mathbb{P}^1$ such that $\alpha_{v_1} =1$. The following simple argument holds for all $p>0$. For any non-zero $Q \in A^p(D_h) \cap H^{(2)}_d$, we must have 
$$
m_{v_1}(Q) > \alpha_{v_1} \left( d + \frac{4}{p} \right) - \frac{2}{p} = d + \frac{2}{p} > d
$$
which is impossible. Thus $A^p(D_h) \cap H^{(2)}_d = \{0\}$ for every $d$, and $A^p(D_h)$ is trivial.

Suppose there are exactly two atoms $v_1,v_2$, with $\alpha_{v_1} + \alpha_{v_2}=1$. If $0\neq Q\in A^p(D_h)\cap H^{(2)}_d$, then
$$
m_{v_j}(Q)> \alpha_{v_j}\left(d+\frac4p\right)-\frac2p,
\qquad j=1,2.
$$
Adding these inequalities yields $m_{v_1}(Q)+m_{v_2}(Q)>d,$ which contradicts
$\sum_{v\in\mathbb P^1}m_v(Q)=d$. Hence $A^p(D_h)\cap H_d^{(2)}=\{0\}$ for every $d$. By Lemma\ref{lem:homog}, $A^p(D_h)=\{0\}$.
\end{proof}

We now treat the $2 \leq p < 4$ case. We record the following lemma to obtain a lower bound of the term $\sum_{d=0}^{M-1} (d - R_{d,p})$ which would be instrumental in proving the remaining case of Theorem \ref{th:[1,4)}.

\begin{lemma}\label{lem:S=1 and infinite atoms}
Suppose $(\alpha_j)_{j \in \mathbb{N}} \subset (0,\infty)$ with $\sum \alpha_j = 1$. For $2 \leq p < 4$ define
$$
r_j(t) = \max \left\{0, \left\lfloor \alpha_j \left( t + \frac{4}{p} \right) - \frac{2}{p} \right \rfloor + 1 \right\}, \quad \text{and} \quad R(t) = \sum r_j(t).
$$
Then $R(t)$ is monotonically increasing and ${\limsup_{T \to \infty} \int\limits_0^T (R(t) -t) \,dt = -\infty}$.
\end{lemma}

\begin{proof}
First, note that $\alpha_j \to 0$ as $j \to \infty$. Since $2 \leq p < 4$, the term $1- \frac{2}{p} \geq 0$ and therefore $\left \lfloor \alpha_j \left( t + \frac{4}{p} \right) + 1 - \frac{2}{p} \right \rfloor \geq 0$. Thus $r_j(t) = \left \lfloor \alpha_j \left( t + \frac{4}{p} \right) + 1 - \frac{2}{p} \right \rfloor$, for all $j$. Since the floor function is monotonically increasing $r_j(t)$ and $R(t)$ are also increasing. Again since $2 \leq p < 4$, it also follows that $0 \leq 1- \frac{2}{p} < \frac{1}{2}$. Choosing sufficiently large $j > J$, there exists $\epsilon > 0$ such that 
$$
\frac{4}{p}\alpha_j + \left(1- \frac{2}{p}\right) + \epsilon < \frac{1}{2},
$$ and by the monotonicity of the floor function it follows that
$$
\left \lfloor \alpha_j \left(t + \frac{4}{p} \right) + 1 - \frac{2}{p} \right \rfloor \leq \left \lfloor \alpha_j t + \frac{1}{2} \right \rfloor.
$$
For every $\alpha > 0$ and $T \geq 0$, we can write 
$$
\int_0^T \left( \left \lfloor \alpha t + \frac{1}{2} \right \rfloor - \alpha t \right) \,dt = \frac{1}{\alpha} \int_{0}^{\{\alpha T\}} \left( \left \lfloor x + \frac{1}{2} \right \rfloor - x \right) \,dx
$$
since $\lfloor x + \frac{1}{2} \rfloor - x$ is periodic function with period $1$ and $\int_0^1 (\lfloor x + \frac{1}{2} \rfloor - x) \,dx = 0$. Moreover, considering the cases $0 \leq \{\alpha T\} \leq \frac{1}{2}$ and $\frac{1}{2} < \{\alpha T\} < 1$, it follows that 
$$
\displaystyle{\int_0^{\{\alpha T\}} \left(\lfloor x + \frac{1}{2} \rfloor - x\right) \,dx \leq 0}.
$$
Since $r_j(t)\leq\lfloor\alpha_j t+\frac12\rfloor$
for every $j>J$, we obtain $\int_0^T(r_j(t)-\alpha_jt)\,dt \leq 0$ for every $j>J$. Thus, for any $K>J$,
$$
\int_0^T (R(t) - t)\,dt = \sum_{j=1}^K \int_0^T (r_j(t) - \alpha_jt) \,dt + \sum_{j=K+1}^\infty \int_0^T (r_j(t)-\alpha_j t)\,dt \leq  \sum_{j=1}^K \int_0^T (r_j(t) - \alpha_jt) \,dt,
$$
and it further follows that
$$
\limsup_{T \to \infty} \frac{1}{T} \int_0^T R(t) - t \,dt \leq \sum_{j=1}^K \lim_{T \to \infty} \frac{1}{T} \int_0^T (r_j(t) - \alpha_j t) \,dt 
= \sum_1^K \left( \frac{4}{p} \alpha_j + \frac{1}{2} - \frac{2}{p} \right).
$$
For arbitrarily large $K$, we have
$$
\limsup_{T \to \infty} \frac{1}{T} \int_0^T (R(t) - t) \,dt \leq \sum_1^J \left( \frac{4}{p} \alpha_j + \frac{1}{2} - \frac{2}{p} \right) - (K-J) \epsilon.
$$
This completes the proof. 
\end{proof}

\subsection{Proof of Theorem \ref{th:[1,4)}} We now complete the proof of Theorem \ref{th:[1,4)}.

\begin{proof}
Proposition \ref{prop:subtwo} proves the theorem for $1 \leq p <2$ and for $2 \leq p <4$, the proof follows from Lemma \ref{lem:mass-support} in the cases when total atomic mass $S < 1$ or when $S=1$ with only finitely many positive atoms. So we need to address the case of atomic mass $S=1$ with infinitely many atoms when $2 \leq p <4$.

Suppose $S=1$ and there are infinitely many positive atoms. Let $\{v_j: j \in \mathbb{N}\}$ are positive atoms, and set $\alpha_j = \alpha_{v_j}$. We also set $R_{d,p} = R(d)$ in the notation of the preceding lemma \ref{lem:S=1 and infinite atoms}. If only finitely many homogeneous degrees were non-zero then $R(d) \geq d+1$ for all but finitely many $d$. By monotonicity of $R$, for sufficiently large $d$, we have
$$
R(t) \geq d+1, \text{  for } d \leq t \leq d+1, \text{ and } \quad \int_d^{d+1} (R(t)-t) \,dt \geq \frac{1}{2}.
$$
But this contradicts Lemma \ref{lem:S=1 and infinite atoms}. Thus, there must be infinitely many positive integers $d$ such that $R(d) \leq d$, and consequently $A^p(D_h) \cap H^{(2)}_d \neq \{0\}$.

This completes the proof.
\end{proof}

\begin{corollary}\label{cor:dimension-invariance}
Let $D_h\subset\mathbb C^2$ be a pseudoconvex balanced domain. Then $\dim A^p(D_h) = \dim A^2(D_h)$, for every $1 \leq p \leq 2$.
\end{corollary}

\begin{proof}
If $h\equiv0$, the assertion is immediate. Suppose $h\not\equiv0$, and let $S$ denote the total projective atomic mass. If $S<1$, Lemma~\ref{lem:mass-support} implies that $A^p(D_h)$ is infinite-dimensional for every $1\leq p\leq2$.

If $S=1$ and there are infinitely many atoms, the same conclusion follows from Proposition~\ref{prop:subtwo}(i) for $1\leq p<2$ and from the proof of
Theorem~\ref{th:[1,4)} for $p=2$. If $S=1$ and there are finitely many atoms, say $N$, then Proposition~\ref{prop:subtwo}(iii) gives $A^p(D_h) = \{0\}$ for $N\leq2$. For $N\geq3$, the proof of Proposition~\ref{prop:subtwo}(ii) also applies when $p=2$, since
$$
\left(\frac2p-1\right) +\left(N-\frac4p\right)\alpha_j =(N-2)\alpha_j>0
$$
when $p=2$.

Thus, for every $1\leq p\leq2$, $A^p(D_h)$ is trivial if and only if $h \equiv 0$ or the total projective atomic mass is one and is supported on at most two points. In all other cases, $A^p(D_h)$ is infinite-dimensional.
\end{proof}

\section{Higher dimensional balanced domains}
We denote by $H^{(n)}_d$ the space of degree $d$ homogeneous polynomials in $n$-variables. We first establish an integrability criterion for balanced domains whose defining functions are constructed from a countable family of linear forms. This criterion will be used to construct pseudoconvex balanced domains with finite-dimensional $p$-Bergman spaces. Recall that a linear form $L$ on a complex vector space $V$ is a complex linear map $L: V \to \mathbb{C}$. We call two linear forms $L_1, L_2$ non-proportional if there is no $\lambda \in \mathbb{C} \setminus \{0\}$ such that $L_1 = \lambda L_2$.
\begin{lemma}\label{lem:linear-integrability}
Let $\ell_j(w)=a_j\cdot w+b_j$ be affine linear functions on $\C^m$ such that
\[
 0<c\le \|(a_j,b_j)\|\le C
\]
for some $c,C>0$. If $\beta_j > 0$ and $\sum_j\beta_j<2$, then
\[
 \prod_j|\ell_j|^{-\beta_j}\in L^1_{\mathrm{loc}}(\C^m).
\]
\end{lemma}

\begin{proof}
Let $B_R$ be the ball of radius $R$ centered at the origin, and fix $0< \gamma < 2$. First, we want to prove that, for each $R > 0$ there exists $M_R > 0$ such that
$$
\int_{B_R} |\ell_j(w)|^{-\gamma} \,dV \leq M_R,
$$
for all $j$. Pick, $\epsilon = \frac{c}{2(R+1)}$.

Suppose $\|a_j\| \leq \epsilon$. Then 
$$
|b_j| \geq \sqrt{c^2 - \epsilon^2} \geq \frac{\sqrt{3}}{2}c, \quad \text{and} \quad |a_j . w| \leq R \|a_j\| \leq \frac{c}{2},
$$
and consequently,
$$
|\ell_j(w)| \geq |b_j| - |a_j .w| > \frac{c}{3}, \quad \text{and} \quad \int_{B_R} |\ell_j(w)|^{-\gamma} \,dV \leq \left( \frac{3}{c} \right)^{\gamma} \vol (B_R).
$$
Otherwise, if $\|a_j\| > \epsilon$ after a unitary change of coordinates, we can write $\ell_j(w) = \|a_j\|w_1 + b_j$. The estimate then follows from Fubini's theorem and the uniform bound
$$
\int_{|\zeta|<R}|\zeta+b|^{-\gamma}\,dA(\zeta) \le \frac{2\pi}{2-\gamma} + \pi R^2, \qquad b \in \C,
$$
obtained by splitting the disk into the regions $|\zeta+b| < 1$ and $|\zeta+b| \ge 1$.

Put $\gamma=\sum_j\beta_j < 2$. By Jensen's inequality (see \cite[Theorem~3.3]{Rudin}),
$$
\prod_j|\ell_j|^{-\beta_j} \le \sum_j\frac{\beta_j}{\gamma}|\ell_j|^{-\gamma}.
$$
Since $0<\gamma<2$, it follows from Tonelli's theorem that
$$
\int_{B_R} \prod_j|\ell_j|^{-\beta_j}\,dV \le \sum_j\frac{\beta_j}{\gamma} \int_{B_R} |\ell_j|^{-\gamma}\,dV \le \sup_j\int_{B_R}|\ell_j|^{-\gamma}\,dV < \infty.
$$
\end{proof}

For a nonzero homogeneous polynomial $Q$ and a nonzero linear form $L$, we denote by $m_L(Q)$ the largest nonnegative integer $k$ such that $L^k$ divides $Q$.

\begin{lemma}\label{lem:hyperplanes}
Let $n\geq 2$,  and  let $\{L_j\}$ be a finite or countably infinite family of nonzero linear forms on $\C^n$ such that every collection of at most $n$ members is linearly independent. Suppose that their coefficients are uniformly bounded and that there exists $z^0\in\C^n$ such that $\inf_j |L_j(z^0)|>0.$ Let $\alpha_j>0$ with $\sum_j \alpha_j = 1$, and define
\begin{equation}\label{eq:potential}
 u(z)=\sum_j\alpha_j\log\frac{|L_j(z)|}{|L_j(z^0)|}, \qquad h=e^u.
\end{equation}
Then $D_h=\{h<1\}$ is a pseudoconvex balanced domain. Moreover, for any nonzero homogeneous polynomial $Q$ of degree $d$ and any $p>0$,
\begin{equation}\label{eq:hyperplane-criterion}
 Q\in A^p(D_h) \quad \Longleftrightarrow \quad m_{L_j}(Q) > \alpha_j\left(d + \frac{2n}{p} \right) - \frac2p \quad \text{for every }j.
\end{equation}
\end{lemma}

\begin{proof}
Put $\widetilde L_j=L_j/L_j(z^0)$. For each positive integer $N$, the series
\[
u_N(z)=\sum_j\alpha_j \max\{\log|\widetilde L_j(z)|,-N\}
\]
converges locally uniformly, since the term $\max\{\log |\tilde{L}_j(z)|, -N\}$ are uniformly bounded on compact subsets of $\C^n$. Thus $u_N$ is plurisubharmonic. Since $u_N$ decreases to $u$ and $u(z^0)=0$, the function $u$ is plurisubharmonic. Moreover,
\[
u(\lambda z)=\log|\lambda|+u(z), \qquad \lambda\in\C\setminus\{0\}.
\]
It follows that $D_h$ is a pseudoconvex balanced domain.

In each affine chart of $\PP^{n-1}$, let $\ell_j$ denote the local representative of $\widetilde L_j$. The coefficient vectors of the $\ell_j$ are uniformly bounded and bounded away from zero, the latter following from $\widetilde L_j(z^0)=1$.

By Lemma~\ref{lem:radial}, a homogeneous polynomial $Q$ of degree $d$ belongs to $A^p(D_h)$ if and only if
$$
 |q|^p \prod_j|\ell_j|^{-(pd+2n)\alpha_j}
$$
is locally integrable in every affine chart, where $q$ is the local representative of $Q$.

Suppose that the inequalities in \eqref{eq:hyperplane-criterion} hold. Fix
$x \in \PP^{n-1}$ and relabel the projective hyperplanes containing $x$ as $H_1,\ldots,H_r$, where $H_j = \{L_j = 0\}$. Since any $n$ elements in $\{L_j\}$ are linearly independent, we have any $r \le n-1$ and $\ell_1,\ldots,\ell_r$ form part of a local coordinate system at $x$.

Factoring out the corresponding powers of the $\ell_j$ from $q$, we obtain
\[
|q|^p\prod_j|\ell_j|^{-(pd+2n)\alpha_j} \le C \prod_{j=1}^r |\ell_j|^{p m_{L_j}(Q)-(pd+2n)\alpha_j} \prod_{j>r}|\ell_j|^{-(pd+2n)\alpha_j}.
\]
Every exponent in the first product is strictly greater than $-2$. Since $\ell_1,\ldots,\ell_r$ are coordinate functions, there exists $s > 1$ such that 
$$
s(p m_{L_j}(Q)-(pd+2n)\alpha_j) > -2,
$$
and thus the first product belongs locally to $L^s$ by Funibi's theroem. Let $s'=s/(s-1)$ and choose $N \ge r$ such that
\[
 (pd+2n)s'\sum_{j>N}\alpha_j<2.
\]
By Lemma~\ref{lem:linear-integrability},
\[
 \prod_{j>N}|\ell_j|^{-(pd+2n)s'\alpha_j} \in L^{1}_{\mathrm{loc}}, \quad \text{and hence,} \quad \prod_{j>N}|\ell_j|^{-(pd+2n)\alpha_j} \in L^{s'}_{\mathrm{loc}}.
\] 
If the tail is empty, the product is understood to be one. Since $\ell_j(x) \ne 0$ for $r < j \le N$, the corresponding finitely many factors are bounded near $x$. Thus the second product belongs to $L^{s'}$ near $x$. Writing 
$$
F = \prod_{j=1}^r |\ell_j|^{p m_{L_j}(Q)-(pd+2n)\alpha_j}, \quad G = \prod_{j>r}|\ell_j|^{-(pd+2n)\alpha_j},
$$
by H\"older's inequality, on a sufficiently small neighborhood of $x$, it follows that
$$
\int FG \,dV \leq \|F\|_{s} \|G\|_{s'} < \infty.
$$
Since $x$ was arbitrary, we conclude that $Q\in A^p(D_h)$.

Conversely, suppose $Q\in A^p(D_h)$. Fix $j$ and write $Q=L_j^kP$, where $k=m_{L_j}(Q)$. Choose a point $x\in H_j$ at which the local representative of $P$ is nonzero. Since the $\ell_i$ are uniformly bounded
on compact subsets of the chart and $\sum_i\alpha_i=1$, the weighted integrand is bounded below almost everywhere near $x$ by a positive constant times
\[
 |\ell_j|^{pk-(pd+2n)\alpha_j}.
\]
Since $\ell_j$ is a local transverse coordinate to $H_j$, local integrability requires
\[
 pk-(pd+2n)\alpha_j>-2.
\]
This proves the inequality in \eqref{eq:hyperplane-criterion} for every $j$ and completes the proof.   
\end{proof}

\begin{corollary}\label{cor:hyperplane-dimension}
Under the hypotheses of Lemma~\ref{lem:hyperplanes}, put
\begin{equation}\label{eq:hyperplane-count}
R_{d,p}=\sum_j\max\left\{0,\left\lfloor\alpha_j\left(d+\frac{2n}{p}\right)
-\frac2p\right\rfloor+1\right\}.
\end{equation}
Then
\begin{equation}\label{eq:hyperplane-dimension}
 \dim(A^p(D_h)\cap H_d^{(n)}) =
 \begin{cases}
 \displaystyle\binom{n-1+d-R_{d,p}}{n-1},
   & R_{d,p}\le d,\\[6pt]
 0,& R_{d,p}>d.
 \end{cases}
\end{equation}
\end{corollary}

\begin{proof}
By Lemma~\ref{lem:hyperplanes}, a nonzero polynomial $Q \in H_d^{(n)}$ belongs to $A^p(D_h)$ if and only if $m_{L_j}(Q)\ge r_j(d)$ for every $j$, where
\[
r_j(d) = \max\left\{0, \left\lfloor\alpha_j\left(d+\frac{2n}{p}\right) -\frac2p\right\rfloor+1\right\}.
\]
Since $r_j(d)>0$ only if $\alpha_j\ge 2/(pd+2n)$, only finitely many of these orders are positive. By hypothesis the linear forms are pairwise non-proportional. Consequently, a homogeneous polynomial belongs to $A^p(D_h)$ if and only if it is divisible by $P_{d,p}=\prod_j L_j^{r_j(d)}.$ This polynomial has degree $R_{d,p}$. If $R_{d,p}>d$, there are no nonzero admissible polynomials of degree $d$. Otherwise, multiplication by $P_{d,p}$ gives a linear isomorphism from $H_{d-R_{d,p}}^{(n)}$ to $A^p(D_h) \cap H_d^{(n)},$ which proves \eqref{eq:hyperplane-dimension}.
\end{proof}

\section{Balanced domains with finite dimensional p-Bergman spaces}
We use the construction of pseudoconvex balanced domains given in the preceding section. To obtain a domain $D_h$ with a nontrivial finite-dimensional $p$-Bergman space, we seek positive weights $\alpha_j$ summing to one for which $R_{d,p}\le d$ for some degree $d$, but $R_{d,p}>d$ for all sufficiently large $d$.

For $p>4$, the expression in \eqref{eq:hyperplane-count} can be written as
\[
 R_{d,p}=\sum_{j=1}^{\infty}
 F_{2/p}\left(\alpha_j\left(d+\frac{2n}{p}\right)\right),
\]
where, for $0<b<1$,
\[
 F_b(t)=\lfloor t+1-b\rfloor,\qquad t\ge0.
\]
We shall construct domains for which the coefficients in the logarithmic series defining $\log h$ decay like $j^{-1/\sigma}$, where $0<\sigma<1$. This leads us to study the asymptotic behavior of the sum
\[
 \sum_{j=1}^{\infty}F_b(yj^{-1/\sigma})
\]
as $y\to\infty$. The second term in its asymptotic expansion is expressed in terms of the \textit{Hurwitz zeta function.}

For $b>0$, the Hurwitz zeta function is defined by
\[
 \zeta(s,b)=\sum_{j=0}^{\infty}(j+b)^{-s}, \qquad \text{Re} s>1.
\]
It admits a meromorphic continuation to $\C$, with a simple pole at $s=1$ of residue one. We will use the following two properties (see \cite[Theorems~12.4 and 12.21, and Section~12.13]{Apostol}):
\begin{equation}\label{eq:hurwitz-zero}
 \zeta(0,b)=\frac12-b,
\end{equation}
and, for $0<\sigma<1$,
\begin{equation}\label{eq:hurwitz-partial-sum}
 \sum_{j=0}^J(j+b)^{-\sigma} = \frac{(J+b+1)^{1-\sigma}}{1-\sigma} +\zeta(\sigma,b)+O((J+1)^{-\sigma})
\end{equation}
as $J\to\infty$.

In this section, we use \eqref{eq:hurwitz-partial-sum} to obtain an asymptotic formula for the sum of the multiplicities required for a homogeneous polynomial to belong to $A^p(D_h)$. The positivity of $\zeta(\sigma,2/p)$ for some $0 < \sigma <1$, when $p>4$, will be essential in the construction of domains with finite-dimensional nontrivial $p$-Bergman spaces. 

\subsection{Finite positive dimension for \texorpdfstring{$p>4$}{p>4}}
We begin with an elementary observation and lemma. The following estimate, which is related to the classical asymmetric divisor problem (see \cite{CZ95,Kuhle96}), will be used in the proof of Theorem~\ref{th:p>4}.

First note that, for $0<b<1$, and for every $t \ge 0$ the cardinality of $\{j \in \mathbb Z_{\ge0}:j\le t-b\}$ is $\lfloor t+1-b\rfloor$. It follows that, $\lfloor t+1-b\rfloor = \sum_{j=0}^{\infty} \mathbf{1}_{[j+b,\infty)}(t).$

\begin{lemma}\label{lem:powercount}
Let $0<\sigma<1$ and $0<b<1$. Define, for $t \ge 0$,
$$
F_b(t)=\lfloor t+1-b\rfloor,\quad \text{and set} \quad Z = \sum_{k=1}^{\infty} k^{-1/\sigma}.
$$
Then 
\begin{equation}\label{eq:powercount}
\sum_{k=1}^{\infty}F_b(yk^{-1/\sigma}) = Zy + \zeta(\sigma,b)y^\sigma + o(y^\sigma),
\end{equation}
as $y \to \infty$.
\end{lemma}

\begin{proof}
Define
$$
g(t)=F_b(t^{-1/\sigma})-t^{-1/\sigma},
$$
for $t > 0$. Since $|F_b(u)-u|\le1$ for every $u\ge0$ and $F_b(u)=0$ for $0\le u<b$, we have
$$
|g(t)|\le1,\qquad g(t)=-t^{-1/\sigma}\quad\text{for }t>b^{-\sigma}.
$$
In particular, $g\in L^1((0,\infty))$. Setting $\delta = y^{-\sigma}$, we obtain
\begin{align*}
\frac{1}{y^\sigma}\left(\sum_{k=1}^\infty F_b(yk^{-1/\sigma})-Zy\right) = \delta\sum_{k=1}^\infty g(k\delta) = \int_0^\infty g\left(\delta\left\lceil t/\delta\right\rceil\right)\,dt.
\end{align*}
Since $g$ is continuous almost everywhere, the integrand converges to $g$ almost everywhere as $\delta\to0^+$. Moreover, it follows that $|g\left(\delta\left\lceil t/\delta\right\rceil\right)| \leq 1$ whenever $0 < t \le b^{-\sigma}$, and $|g\left(\delta\left\lceil t/\delta\right\rceil\right)| \leq t^{-1/\sigma}$ whenever $t > b^{-\sigma}$. Thus, by the dominated convergence theorem,
$$
\lim_{y\to\infty} \frac{\sum_{k=1}^\infty F_b(yk^{-1/\sigma})-Zy}{y^\sigma} = \int_0^\infty g(t)\,dt.
$$

Further since $F_b(u) = \sum_{j=0}^\infty \mathbf{1}_{[j+b,\infty)}(u),$ by the change of variables $u = t^{-1/\sigma}$ and Tonelli's theorem, we have
\begin{align*}
 \int_0^\infty g(t)\,dt &=\lim_{N\to\infty}\sigma
\int_0^{N+b}\frac{F_b(u)-u}{u^{1+\sigma}}\,du =\lim_{N\to\infty}\left(\sum_{j=0}^{N-1}\sigma\int_{j+b}^{N+b}
u^{-1-\sigma}\,du -\frac{\sigma(N+b)^{1-\sigma}}{1-\sigma}
 \right)\\
&=\lim_{N\to\infty}\left(\sum_{j=0}^{N-1}(j+b)^{-\sigma} -\frac{(N+b)^{1-\sigma}}{1-\sigma} +\frac{b}{(N+b)^\sigma}\right) =\zeta(\sigma,b),
\end{align*}
where the last equality follows from \eqref{eq:hurwitz-partial-sum}. This proves \eqref{eq:powercount}.
\end{proof}

Now we shall prove Theorem \ref{th:p>4}.

\begin{proof}[Proof of Theorem~\ref{th:p>4}]
Fix $n\ge2$ and $p>4$. Since $\zeta(0,2/p)=\frac12-\frac2p>0,$ we can choose $0<\sigma<1$ such that $\zeta(\sigma,2/p)>0$. In view of Lemma~\ref{lem:powercount}, we shall use weights proportional to $k^{-1/\sigma}$ to ensure that $R_{d,p}>d$ for all sufficiently large $d$. To obtain a nonzero integrable polynomial, we assign most of the mass to one linear form and distribute the remaining mass among infinitely many linear forms.

Put $Z=\sum_{k=1}^{\infty}k^{-1/\sigma}$ and let $M$ be a positive integer. Choose pairwise distinct numbers $t_0,t_{k,s}\in[1,2]$, where $k\ge1$ and $1\le s\le M$, and define
\[
 L_0(z)=\sum_{j=1}^n t_0^{j-1}z_j,\qquad
 L_{k,s}(z)=\sum_{j=1}^n t_{k,s}^{j-1}z_j.
\]
By the Vandermonde determinant formula, any $n$ distinct members of this family are linearly independent. Moreover, their coefficients are uniformly bounded and $L_0(e_1)=L_{k,s}(e_1)=1$, where $e_1=(1,0,\ldots,0)$. Thus the family satisfies the hypotheses of the
hyperplane construction in Lemma \ref{lem:hyperplanes}. For a positive integer $M$ and $0<\eta<1$, set
$$
\alpha_0=1-\eta,\qquad \alpha_{k,s}=\frac{\eta}{MZk^{1/\sigma}},
\quad k\ge1,\quad 1\le s\le M.
$$
Since
$$
\alpha_0+\sum_{k=1}^{\infty}\sum_{s=1}^M\alpha_{k,s} = 1 -\eta+\frac{\eta}{Z} \sum_{k=1}^{\infty}k^{-1/\sigma}=1,
$$
by Lemma~\ref{lem:hyperplanes},
$$
\log h(z)=(1-\eta)\log|L_0(z)| +\frac{\eta}{MZ} \sum_{k=1}^{\infty}k^{-1/\sigma} \sum_{s=1}^M\log|L_{k,s}(z)|
$$
defines a pseudoconvex balanced domain $D_h=\{h<1\}$. Let $D_h$ be the corresponding pseudoconvex balanced domain.

For each nonnegative integer $d$, put $x=\eta(d+2n/p)$. By \eqref{eq:hyperplane-count}, since $2/p<1$, we have
\begin{equation}\label{eq:power-R}
 R_{d,p} =\left\lfloor d+\frac{2(n-1)}p-x\right\rfloor+1+M\sum_{k=1}^{\infty} F_{2/p}\left(\frac{x}{MZk^{1/\sigma}}\right).
\end{equation}

For any fixed choice of $M$ and $\eta$, we have $x\to\infty$ as $d\to\infty$. Applying Lemma~\ref{lem:powercount} with $b=2/p$ and $y=x/(MZ)$, we obtain
\[
 M\sum_{k=1}^{\infty} F_{2/p}\left(\frac{x}{MZk^{1/\sigma}}\right)
 =x+Cx^\sigma+o(x^\sigma),
\]
where $C=M^{1-\sigma}Z^{-\sigma}\zeta(\sigma,2/p)>0$. Substituting this into \eqref{eq:power-R}, we obtain
\[
 R_{d,p}=d+Cx^\sigma+o(x^\sigma).
\]
Thus $R_{d,p}>d$ for all sufficiently large $d$, and it follows from Corollary~\ref{cor:hyperplane-dimension} and the homogeneous Taylor expansion that $A^p(D_h)$ is finite-dimensional.

It remains to choose $M$ and $\eta$ so that $A^p(D_h)$ is nontrivial. To this end, we seek a positive integer $d_0$ for which the first term on the right-hand side of \eqref{eq:power-R} equals $d_0$ and the second term vanishes. Since $F_{2/p}(t)=0$ for $0\le t<2/p$,
these conditions are satisfied if, at $d=d_0$,
\[
 \frac{2(n-1)}p < x < \min\left\{\frac{2(n-1)}p+1,\frac{2MZ}p\right\}.
\]
Since $Z>1$, choosing $M=n+1$ makes this interval nonempty. Fix $x_0$ in this interval and choose a positive integer $d_0$ sufficiently large so that
\[
 \eta=\frac{x_0}{d_0+2n/p}\in(0,1).
\]
With this choice, $x=x_0$ at $d=d_0$, and hence $R_{d_0,p}=d_0$. By Corollary \ref{cor:hyperplane-dimension}, the space $A^p(D_h)\cap H_{d_0}^{(n)}$ is one-dimensional. In particular, $A^p(D_h)$ is nontrivial.
\end{proof}

\subsection{Prescribing the dimension for \texorpdfstring{$p\ge8$}{p>=8}} 
In Theorem \ref{th:p>4}, we used weights with the power decay law to ensure $R_{d,p} > d$ for all sufficiently large $d$. However, this is not sufficient to determine all the homogeneous polynomials that belong in $A^p(D_h)$. To prescribe the dimension, we need an exact description of all degrees $d$ for which $R_{d,p} \leq d$. It would be sufficient to determine the intervals of $d$ such that inside such intervals we have precisely $R_{d,p} = d$ assuring each homogeneous component is one dimensional, and $R_{d,p} > d$ outside these intervals of $d$ forcing each corresponding homogeneous component to be trivial.

The following simple lemma is an important step to construct the coefficients
in the logarithmic series defining $\log h$.

\begin{lemma}\label{lem:binary}
For every real $y\ge0$,
\begin{equation}\label{eq:dyadic-round}
 \sum_{k\ge1}\left\lfloor\frac{y}{2^k}+\frac12\right\rfloor =\lfloor y\rfloor.
\end{equation}
Moreover, for every $y\ge1/2$,
\begin{equation}\label{eq:binary-lower}
 \sum_{k\ge1}\left\lfloor\frac{y}{2^k}+\frac34\right\rfloor>y.
\end{equation}
\end{lemma}

\begin{proof}
For any $x \in \mathbb{R}$, it follows that $\lfloor x+ 1/2 \rfloor = \lfloor 2x \rfloor - \lfloor x \rfloor$. Applying this we obtain
$$
\sum_{k=1}^N\left\lfloor\frac{y}{2^k}+\frac12\right\rfloor = \lfloor y\rfloor-\left\lfloor\frac{y}{2^N}\right\rfloor.
$$
The last term vanishes for sufficiently large $N$ which proves the first part \eqref{eq:dyadic-round}. 

Now suppose $y \ge 1/2$. There is an integer $k \ge 1$ such that $1/4 \le y/2^k < 1/2$. For this $k$, we have
$$
 \left\lfloor\frac{y}{2^k}+\frac34\right\rfloor=1, \qquad
 \left\lfloor\frac{y}{2^k}+\frac12\right\rfloor=0.
$$
Since the floor function is increasing, it follows that $\left\lfloor\frac{y}{2^k}+\frac34\right\rfloor \geq \left\lfloor\frac{y}{2^k}+\frac12\right\rfloor$ and therefore the sum in \eqref{eq:binary-lower} is at least $\lfloor y \rfloor + 1$ which is larger than $y$.
\end{proof}

\begin{proof}[Proof of Theorem~\ref{th:p greater than 8}]
Fix $n\ge2$, $p\ge8$ and a positive integer $m$. Set
\[
 M=\left\lfloor\frac{n-1}{2}\right\rfloor+1.
\]
Choose pairwise distinct numbers $t_0,t_{k,s}\in[1,2]$, where $k\ge1$ and $1\le s\le M$, and define
\[
 L_0(z)=\sum_{j=1}^n t_0^{j-1}z_j,\qquad L_{k,s}(z)=\sum_{j=1}^n t_{k,s}^{j-1}z_j.
\]
For $0<\eta<1$, define $h_\eta$ by
\[
 \log h_\eta(z) =(1-\eta)\log|L_0(z)| +\frac{\eta}{M}\sum_{k=1}^{\infty}\frac{1}{2^k} \sum_{s=1}^M\log|L_{k,s}(z)|.
\]
Since $(1-\eta)+\frac{\eta}{M} \sum_{k=1}^{\infty}\sum_{s=1}^M\frac{1}{2^k}=1,$
it follows from Lemma~\ref{lem:hyperplanes} that $D_\eta:=\{h_\eta<1\}$ is a pseudoconvex balanced domain.

As above, set $x=\eta(d+2n/p)$. Then
\begin{equation}\label{eq:dyadic-R}
 R_{d,p}=\max\left\{0,\left\lfloor d+\frac{2(n-1)}p-x\right\rfloor+1\right\}
 +M\sum_{k\ge1}F_{2/p}\left(\frac{x}{M2^k}\right).
\end{equation}
We claim that
\begin{equation}\label{eq:window}
 R_{d,p}\le d \quad \Longleftrightarrow \quad \frac{2(n-1)}p<x<\frac{4M}p.
\end{equation}
Indeed, in this interval,
\[
 0<x-\frac{2(n-1)}p<\frac{2(2M-n+1)}p\le\frac4p\le\frac12.
\]
Hence the first term in \eqref{eq:dyadic-R} equals $d$. The second term vanishes because $x/(2M)<2/p$. Thus $R_{d,p}=d$ in this interval.

If $x\le2(n-1)/p$, the first term is at least $d+1$. If $4M/p\le x<M/2$, then $F_{2/p}(x/(2M))\ge1$, so
\[
 R_{d,p}>d+\frac{2(n-1)}p-x+M>d.
\]
Finally, if $x\ge M/2$, then $1-2/p\ge3/4$ and Lemma~\ref{lem:binary} gives
\[
 M\sum_{k\ge1}F_{2/p}\left(\frac{x}{M2^k}\right) \ge M\sum_{k\ge1}\left\lfloor\frac{x}{M2^k}+\frac34\right\rfloor
 >x.
\]
Since the first term in \eqref{eq:dyadic-R} is strictly larger than $d+2(n-1)/p-x$, we again have $R_{d,p}>d$. This proves \eqref{eq:window}.

For every admissible degree, the only vanishing condition is
divisibility by $L_0^d$. Consider the open interval $I_\eta=\left(\frac{2(n-1)}{p\eta}-\frac{2n}p, \frac{4M}{p\eta}-\frac{2n}p\right).$
By the above computation and Lemma \ref{lem:hyperplanes}, it follows that
$$
A^p(D_\eta)\cap H_d^{(n)} =
 \begin{cases}
 \operatorname{span}\{L_0^d\},&d\in I_\eta,\\
 \{0\},&d\notin I_\eta.
 \end{cases}
$$
Consequently, by Lemma \ref{lem:homog}, $A^p(D_\eta) =\text{span}\{L_0^d:d\in I_\eta\cap \mathbb Z_{\ge0}\}.$ In particular, $\dim A^p(D_\eta)$ is the number of non-negative integers in $I_\eta.$

Set 
$$
\eta_0 = \frac{2(2M-(n-1))}{pm} \in (0,1).
$$ Then $I_{\eta_0}=(a,a+m)$, where $a=\frac{(n-1)m}{2M-n+1}-\frac{2n}{p} \ge\frac{n-1}{2}-\frac n4\ge0.$
If $a\notin\mathbb Z$, take $\eta=\eta_0$. If $a\in\mathbb Z$, choose $\eta<\eta_0$ sufficiently close to $\eta_0$ so that
\[
 I_\eta\cap\mathbb Z_{\ge0}=\{a+1,\ldots,a+m\}.
\]
In either case, $\dim A^p(D_\eta)=m$.

This completes the proof.
\end{proof}

\section{Further questions}

Theorems~\ref{th:[1,4)} and \ref{th:p>4} leave open
the following question.

\medskip
\noindent\textbf{Question 1.}
Does there exist a pseudoconvex balanced domain
$D_h\subset\mathbb C^2$ such that
$0<\dim A^4(D_h)<\infty$?

\medskip

The proof of Theorem~\ref{th:[1,4)} for $2\le p<4$ relies on the fact that
$$
\int_0^1 \left(\left\lfloor t+1-\frac2p\right\rfloor-t\right)dt =\frac12-\frac2p<0.
$$
For $p=4$, this integral vanishes. On the other hand, the construction in the proof of Theorem~\ref{th:p>4} requires $\zeta(\sigma,2/p)>0$ for some $0<\sigma<1$. This is not possible when $p=4$, since
\[
\zeta(\sigma,1/2)=(2^\sigma-1)\zeta(\sigma)<0, \qquad 0<\sigma<1.
\]

By Lemma~\ref{lem:mass-support} and the dimension formula for homogeneous components, Question 1 is equivalent to the following number theoretic question.

\noindent\textbf{Question 2.}
Does there exist a sequence of positive real numbers $(\alpha_j)_{j\ge1}$ with $\sum_{j\ge1}\alpha_j=1$ such that
$$
\sum_{j\ge1}\left\lfloor t\alpha_j+\frac12\right\rfloor<t
$$
for some positive integer $t$, but
$$
\sum_{j\ge1}\left\lfloor t\alpha_j+\frac12\right\rfloor \ge t
$$
for every sufficiently large positive integer $t$?

\medskip

It also remains to determine whether every positive integer can be realized as the dimension of $A^p(D_h)$ for a pseudoconvex balanced domain $D_h \subset \mathbb C^2$ when $4<p<8$.

\section{Appendix}
\begin{proposition}\label{prop:simultaneous-approximation}
Let $\alpha_1,\ldots,\alpha_N$ be positive real numbers such that $\sum_{1}^N \alpha_j = 1.$ Then there exist a sequence of positive integers $(q_k)_{k \in \mathbb{N}}$ diverging to infinity and, for each $j = 1,\ldots,N$, a sequence of nonnegative integers $(a_{j,k})_{k \in \mathbb{N}}$ such that $\sum_{j=1}^N a_{j,k}=q_k$ for every $k$, and
$$
\lim_{k\to\infty}(a_{j,k}-q_k\alpha_j)=0
$$
for every $j = 1, \ldots, N$.
\end{proposition}

\begin{proof}
By Dirichlet's theorem on simultaneous Diophantine approximation (see, for instance, \cite[Section 1]{FS17}), there exist a sequence of positive integers $(q_k)_{k \in \mathbb{N}}$ tending to infinity and integers $(a_{j,k})_{k \in \mathbb{N}}$ satisfying 
$$
|q_k\alpha_j-a_{j,k}|\leq q_k^{-1/N}
$$ for every $j=1,\ldots,N$ and every $k$. If all the $\alpha_j$ are rational, such sequences can be obtained by taking $q_k$ to be multiples of a common denominator.

Since $\alpha_j>0$ and $q_k\to\infty$, we have $a_{j,k}>0$ for all sufficiently large $k$. Furthermore, using $\sum_{j=1}^N\alpha_j=1$, we obtain
\begin{align*}
\left|\sum_{j=1}^N a_{j,k}-q_k\right|
&=\left|\sum_{j=1}^N (a_{j,k}-q_k\alpha_j) \right| \leq\sum_{j=1}^N|a_{j,k}-q_k\alpha_j| \leq Nq_k^{-1/N}.
\end{align*}
The right-hand side tends to zero as $k\to\infty$. Since $\sum_{j=1}^N a_{j,k}-q_k$ is an integer, it follows that
$$
\sum_{j=1}^N a_{j,k}=q_k
$$
for all sufficiently large $k$. To complete the proof we discard these first finitely many terms and relabel the sequences.
\end{proof}

\bibliographystyle{alpha}
\bibliography{references}

\end{document}